\documentclass[11pt]{amsart}

\usepackage{amsmath,amssymb,amsfonts,amsthm}
\usepackage[margin=1in]{geometry}
\usepackage[colorlinks=true,linkcolor=blue,citecolor=blue,urlcolor=blue]{hyperref}

\theoremstyle{plain}
\newtheorem{theorem}{Theorem}
\newtheorem{proposition}[theorem]{Proposition}
\newtheorem{lemma}[theorem]{Lemma}
\newtheorem{corollary}[theorem]{Corollary}

\theoremstyle{definition}
\newtheorem{definition}{Definition}

\theoremstyle{remark}

\begin{document}

\title[Estimates for discrete energies on spheres]{Estimates for discrete energies on spheres of arbitrary dimension}

\author{Tetiana Stepaniuk}
\address{Department of the Theory of Functions, Institute of Mathematics of the National Academy of Sciences of Ukraine, 3 Tereshchenkivska St., Kyiv, 01024, Ukraine}
\email{stepaniuk.tet@gmail.com}


\begin{abstract}
In this paper we obtain upper and lower estimates for the worst-case integration error in generalized Sobolev spaces on spheres of arbitrary dimension. The results yield upper and lower bounds for discrete energies whose Legendre--Fourier coefficients decay to zero approximately like power functions.
\end{abstract}

\maketitle

\section{Introduction}\label{sec1}

Let $\mathbb{S}^{d}=\{\mathbf{x}\in\mathbb{R}^{d+1}: |\mathbf{x}|=1\}$, $d\geq2$, be the unit
sphere in the Euclidean space $\mathbb{R}^{d+1}$, equipped with the Lebesgue measure
$\sigma_{d}$ normalized by $\sigma_{d}(\mathbb{S}^{d})=1$.

The integral of a continuous real-valued function
$f: \mathbb{S}^{d}\rightarrow\mathbb{R}$ with respect to the normalized surface area measure
on $\mathbb{S}^{d}$,
\begin{equation*}
\mathrm{I}(f):=\int_{\mathbb{S}^{d}}f(\mathbf{x})\,d\sigma_{d}(\mathbf{x}),
\end{equation*}
is approximated by an $N$-point numerical integration rule
\begin{equation*}
  Q[X_{N},\omega](f)=Q[X_{N},(\omega_{j})_{j=1}^{N}](f):=
  \sum\limits_{i=1}^{N}\omega_{i}f(\mathbf{x}_{i})
\end{equation*}
with nodes $\mathbf{x}_{1},\ldots,\mathbf{x}_{N}\in\mathbb{S}^{d}$ and
associated weights $\omega_{1},\ldots,\omega_{N}\in\mathbb{R}$. We always
assume that the weights satisfy
$\sum_{i=1}^{N}\omega_{i}=1$.

By $Q[X_{N}]$ we denote the equal-weight numerical integration rule
\begin{equation*}
Q[X_{N}](f):=\frac{1}{N}\sum\limits_{i=1}^{N}f(\mathbf{x}_{i}).
\end{equation*}
In the literature, equal-weight cubature is often called quasi-Monte Carlo (QMC)
integration (see Niederreiter~\cite{Niederreiter_1992} for the case of the unit cube).

In this paper we establish upper and lower estimates for the worst-case
integration error in some reproducing kernel Hilbert spaces on the unit sphere.

Recall that a Hilbert space $B$ of functions on $\mathbb{S}^{d}$ is called a
reproducing kernel Hilbert space if there exists a kernel
$K_{B}:\mathbb{S}^{d}\times\mathbb{S}^{d}\rightarrow\mathbb{R}$ with the following
properties:
(i) $K_{B}(\mathbf{x},\mathbf{y})=K_{B}(\mathbf{y},\mathbf{x})$ for
all $\mathbf{x},\mathbf{y}\in \mathbb{S}^{d}$;
(ii) $K_{B}(\cdot,\mathbf{x})\in B$ for every fixed $\mathbf{x}\in \mathbb{S}^{d}$; and
(iii) the reproducing property
\begin{equation*}
(f,K_{B}(\cdot,\mathbf{x}))_{B}=f(\mathbf{x})
\quad \forall f\in B, \quad \forall
\mathbf{x} \in \mathbb{S}^{d}.
\end{equation*}

In what follows we need $K_{B}$ to be a continuous function. For the Sobolev
spaces $\mathbb{H}^{s}(\mathbb{S}^{d})$ this is the case for $s>\frac{d}{2}$,
whereas for $s=\frac{d}{2}$ the kernel is singular, which reflects the fact that
this space contains discontinuous functions.

The worst-case (quadrature) error of the rule $Q[X_{N},\omega]$ in a
Banach space $B$ of continuous functions on $\mathbb{S}^{d}$ with norm
$\|\cdot\|_{B}$ is defined by
\begin{equation}\label{wce}
 \mathrm{wce}(Q[X_{N},\omega];B):=\sup\limits_{f\in B,\ \|f\|_{B}\leq1}
 |Q[X_{N},\omega](f)-\mathrm{I}(f)|.
\end{equation}

If $B$ is a reproducing kernel Hilbert space with a zonal kernel
$K_{B}(\mathbf{x},\mathbf{y})=K_{B}(\langle\mathbf{x},\mathbf{y}\rangle)$, the worst-case
error can be represented as (see, e.g., \cite{Brauchart-Saff-Sloan+2014:qmc_designs})
\begin{equation*}
 \mathrm{wce}(Q[X_{N},\omega];B)^{2}=\sum\limits_{i,j=1}^{N}\omega_{i}\omega_{j} \tilde{K}_{B}(\langle \mathbf{x}_{i}, \mathbf{x}_{j}\rangle),
\end{equation*}
where $\tilde{K}_{B}$ is obtained from $K_{B}$ by subtracting the constant
$\int_{\mathbb{S}^{d}}\int_{\mathbb{S}^{d}}K_{B}(\langle\mathbf{x},\mathbf{y}\rangle)\,d\sigma_{d}(\mathbf{x})\,d\sigma_{d}(\mathbf{y})$.
Consequently, estimates for $\mathrm{wce}(Q[X_{N}];B)$ immediately yield
estimates for the discrete energy
\begin{equation*}
E(K_{B}, X_{N}):=
\frac{1}{N^{2}}\sum\limits_{k,j=1}^{N}
K_{B}(\langle\mathbf{x}_{k},\mathbf{x}_{j}\rangle).
\end{equation*}

The worst-case error on the sphere for various reproducing kernel Hilbert spaces
was studied in
\cite{BrauchartDick2013,Brauchart-Hesse2007:numerical_integration,BrauchartDickSaffSloanWangWomersley,Brauchart-Saff-Sloan+2014:qmc_designs,GrabnerStepanyukComplexity,HesseSloan2005,HesseSloan2006,Hesse2006:lower_cubature}.
Hesse and Sloan \cite{HesseSloan2005,HesseSloan2006} established error bounds
in Sobolev spaces on $\mathbb{S}^{2}$, and Brauchart and Hesse
\cite{Brauchart-Hesse2007:numerical_integration} extended this analysis to
spheres of arbitrary dimension. Brauchart and Dick \cite{BrauchartDick2013}
connected worst-case integration errors with generalized discrepancies through
an extension of Stolarsky's invariance principle. Brauchart, Saff, Sloan and
Womersley \cite{Brauchart-Saff-Sloan+2014:qmc_designs} introduced QMC designs,
which attain the optimal convergence rate $N^{-s/d}$ in
$\mathbb{H}^{s}(\mathbb{S}^{d})$ for $s>d/2$; the relation between worst-case
errors and coverings of the sphere by spherical caps was studied in
\cite{BrauchartDickSaffSloanWangWomersley}. Grabner and Stepanyuk
\cite{GrabnerStepanyukComplexity} obtained error bounds in spaces with
logarithmic weights at the critical smoothness $s=d/2$.

On the unit cube $[0,1]^{d}$, worst-case errors of numerical integration in
reproducing kernel Hilbert spaces, including weighted Sobolev and Korobov
spaces, have been studied in
\cite{Hickernell1998,SloanWozniakowski1998,SloanKuoJoe2002a,SloanKuoJoe2002b,Kuo2003,DickPillichshammer2005}.

The paper is organized as follows.
Section~\ref{prelim} provides the necessary definitions and background on
Jacobi polynomials.
In Section~\ref{upper_results} we obtain upper estimates for the worst-case
error in the spaces $\mathbb{H}^{\psi}_{d}(\mathbb{S}^{d})$; here we use
spherical $t$-designs with $t\asymp N^{1/d}$, which exist by
\cite{Bondarenko-Radchenko-Viazovska2013,Bondarenko-Radchenko-Viazovska2015:well_separated}.
Section~\ref{lower_results} gives lower estimates for the worst-case error in
the same spaces.
In Section~\ref{MainResults_energies} we derive estimates for the discrete
energies.
Section~\ref{upper_results_jittered} contains upper estimates for the
worst-case error in $\mathbb{H}^{\psi}_{d}(\mathbb{S}^{d})$ for jittered sampling.
Finally, Section~\ref{QMC} discusses QMC designs for
$\mathbb{H}^{\psi}_{d}(\mathbb{S}^{d})$ and low-discrepancy sequences.

\section{Preliminaries}\label{prelim}

\subsection{Basic notation}

We write $a_{n}\asymp b_{n}$ to mean that there exist positive constants $C_{1}$ and
$C_{2}$ independent of $n$ such that $C_{1}a_{n}\leq b_{n}\leq C_{2}a_{n}$ for
all $n$. We write $a_{n}\ll b_{n}$ ($a_{n}\gg b_{n}$) to mean that there exists
a positive constant $C$ independent of $n$ such that $a_{n}\leq C b_{n}$
($a_{n}\geq C b_{n}$) for all $n$.

We use the Pochhammer symbol $(a)_{n}$, defined by
\begin{equation}\label{Pochhammer}
  (a)_{0}:=1, \quad (a)_{n}:=a(a+1)\cdots(a+n-1) = \frac{\Gamma(n+a)}{\Gamma(a)}  \quad \text{for }
  n\in \mathbb{N},\ a\in \mathbb{R}.
\end{equation}
For fixed $a,b$ the following asymptotic equality holds:
\begin{equation}\label{gamma}
 \frac{\Gamma(n+a)}{\Gamma(n+b)}= n^{a-b}\Big(1+\mathcal{O}\Big(\frac{1}{n}\Big) \Big) \quad \text{as } n\rightarrow \infty.
\end{equation}

As usual, we denote by $\{Y_{\ell,k}^{(d)}: k=1,\ldots, Z(d,\ell)\}$ a collection of
$L_{2}$-orthonormal real spherical harmonics (homogeneous harmonic polynomials
in $d+1$ variables restricted to $\mathbb{S}^{d}$) of degree $\ell$
(see, e.g., \cite{Mueller1966:spherical_harmonics}).
The space of spherical harmonics of exact degree $\ell\in\mathbb{N}_{0}$ on
$\mathbb{S}^{d}$ has dimension
\begin{equation}\label{Zd}
  Z(d,0)=1,\quad Z(d,\ell)=(2\ell+d-1)
  \frac{\Gamma(\ell+d-1)}{\Gamma(d)\Gamma(\ell+1)}\sim
  \frac{2}{\Gamma(d)}\ell^{d-1}, \quad \ell\rightarrow\infty.
\end{equation}
Each spherical harmonic $Y_{\ell,k}^{(d)}$ of exact degree $\ell$ is an
eigenfunction of the negative Laplace--Beltrami operator $-\Delta^{*}_{d}$ with
eigenvalue $\lambda_{\ell}:=\ell(\ell+d-1)$.

The spherical harmonics of degree $\ell$ satisfy the addition theorem
\begin{equation}\label{additiontheorem}
 \sum\limits_{k=1}^{Z(d,\ell)}Y_{\ell,k}^{(d)}(\mathbf{x})Y_{\ell,k}^{(d)}(\mathbf{y})=Z(d,\ell)P_{\ell}^{(d)}(\langle\mathbf{x},\mathbf{y}\rangle),
\end{equation}
where $P_{\ell}^{(d)}$ is the $\ell$-th generalized Legendre polynomial,
normalized by $P_{\ell}^{(d)}(1)=1$ and orthogonal on the interval $[-1,1]$
with respect to the weight function $(1-t^{2})^{d/2-1}$. These functions are
zonal spherical harmonics on $\mathbb{S}^{d}$. Note that
\begin{equation}\label{Jacobigegenbauer}
 Z(d,n)P_{n}^{(d)}(x)=\frac{n+\lambda}{\lambda}C_{n}^{\lambda}(x), \qquad
  P_{n}^{(d)}(x)=\frac{n!}{(d/2)_{n}}\mathcal{P}_{n}^{(\frac{d}{2}-1, \frac{d}{2}-1)}(x),
\end{equation}
where $C_{n}^{\lambda}(x)$ is the $n$-th Gegenbauer polynomial with index
$\lambda=\frac{d-1}{2}$ and $\mathcal{P}_{n}^{(\frac{d}{2}-1,\frac{d}{2}-1)}(x)$ is the
Jacobi polynomial of degree $n$ with indices $\alpha=\beta= \frac{d}{2}-1$.

\subsection{Jacobi polynomials}\label{jacobi}

The Jacobi polynomials $\mathcal{P}_{\ell}^{(\alpha,\beta)}(x)$ are the polynomials
orthogonal on the interval $[-1,1]$ with respect to the weight function
$w_{\alpha,\beta}(x)=(1-x)^{\alpha}(1+x)^{\beta}$ and normalized by the
relation (see, e.g., \cite[(5.2.1)]{Magnus-Oberhettinger-Soni1966:formulas_theorems})
\begin{equation}\label{JacobiMax}
  \mathcal{P}_{\ell}^{(\alpha,\beta)}(1)=\binom {\ell+\alpha}\ell=
  \frac{(1+\alpha)_{\ell}}{\ell!}\sim\frac{1}{\Gamma(1+\alpha)}\ell^{\alpha},
  \quad \alpha,\beta>-1.
\end{equation}
Moreover,
\begin{equation}\label{JacobiMinus}
 \mathcal{P}_{\ell}^{(\alpha,\beta)}(-x)=(-1)^{\ell} \mathcal{P}_{\ell}^{(\beta,\alpha)}(x).
\end{equation}

For fixed $\alpha, \beta>-1$ and $0< \theta<\pi$, the following relation
gives an asymptotic approximation as $\ell\rightarrow\infty$ (see,
e.g., \cite[Theorem~8.21.13]{Szegoe1975:orthogonal_polynomials}):
\begin{multline*}
  \mathcal{P}_{\ell}^{(\alpha,\beta)}(\cos \theta)=\frac{1}{\sqrt{\pi}}\ell^{-1/2}
  \Big(\sin\frac{\theta}{2}\Big)^{-\alpha-1/2}
  \Big(\cos\frac{\theta}{2}\Big)^{-\beta-1/2}\\
  \times\Big\{\cos \Big(\Big(\ell+\frac{\alpha+\beta+1}{2}\Big)\theta-
  \frac{2\alpha+1}{4}\pi\Big)+\mathcal{O}\big((\ell\sin\theta)^{-1}\big)\Big\}.
\end{multline*}
Thus, for
$c_{\alpha,\beta}\ell^{-1}\leq\theta\leq\pi-c_{\alpha,\beta}\ell^{-1}$, this
asymptotic equality yields
\begin{equation}\label{JacobiIneq}
   |\mathcal{P}_{\ell}^{(\alpha,\beta)}(\cos \theta)|\leq \tilde{c}_{\alpha,\beta}
   \ell^{-1/2}(\sin\theta)^{-\alpha-1/2}+
 \tilde{c}_{\alpha,\beta}\ell^{-3/2}(\sin\theta)^{-\alpha-3/2}, \quad\alpha\geq\beta.
\end{equation}

If $\alpha,\beta$ are real and $c$ is a fixed positive constant, then as
$\ell\rightarrow\infty$ (see, e.g.,
\cite[(5.2.3)]{Magnus-Oberhettinger-Soni1966:formulas_theorems})
\begin{equation}\label{JacobiIneq1}
|\mathcal{P}_{\ell}^{(\alpha,\beta)}(\cos \theta)|=\begin{cases}
  \mathcal{O}\big(\theta^{-\frac{1}{2}-\alpha}\ell^{-\frac{1}{2}}\big) & \text{if }
  \frac{c}{\ell}\leq \theta\leq \frac{\pi}{2}, \\[1mm]
\mathcal{O}(\ell^{\alpha}) & \text{if }  0 \leq \theta\leq\frac{c}{\ell}.
  \end{cases}
\end{equation}

We will also use the formula (see, e.g.,
\cite[(4.5.3)]{Szegoe1975:orthogonal_polynomials})
\begin{equation}\label{ChristoffelDarbu}
 \sum\limits_{\ell=0}^{n}\frac{2\ell+\alpha+\beta+1}{\alpha+\beta+1}\frac{(\alpha+\beta+1)_{\ell}}{(\beta+1)_{\ell}}\mathcal{P}_{\ell}^{(\alpha, \beta)}(t)=
  \frac{(\alpha+\beta+2)_{n}}{(\beta+1)_{n}}\mathcal{P}_{n}^{(\alpha+1,\beta)}(t).
\end{equation}
Choosing $\alpha=\beta=\frac{d}{2}-1$ and taking into account
\eqref{Zd} and \eqref{Jacobigegenbauer}, formula \eqref{ChristoffelDarbu}
reads
\begin{equation}\label{ChristoffelDarbu1}
 \sum\limits_{r=0}^{\ell}Z(d,r)P_{r}^{(d)}(t)=
  \sum\limits_{r=0}^{\ell}\frac{2r+d-1}{d-1}\frac{(d-1)_{r}}{(d/2)_{r}}\mathcal{P}_{r}^{(\frac{d}{2}-1,\frac{d}{2}-1)}(t)
=
  \frac{(d)_{\ell}}{(d/2)_{\ell}}\mathcal{P}_{\ell}^{(\frac{d}{2}, \frac{d}{2}-1)}(t).
\end{equation}
Substituting $\alpha=\frac{d}{2}-1+k$ and $\beta=\frac{d}{2}-1$, formula \eqref{ChristoffelDarbu} gives
\begin{equation}\label{ChristoffelDarbu2}
  \sum\limits_{r=0}^{\ell}\frac{2r+d-1+k}{d-1+k}\frac{(d-1+k)_{r}}{(d/2)_{r}}
  \mathcal{P}_{r}^{(\frac{d}{2}-1+k,\frac{d}{2}-1)}(t)=
  \frac{(d+k)_{\ell}}{(d/2)_{\ell}}\mathcal{P}_{\ell}^{(\frac{d}{2}+k,\frac{d}{2}-1)}(t).
\end{equation}

\subsection{Classes of functions}\label{set}

Denote by ${\mathfrak M}$ the set of all positive, continuous, convex (downward)
functions $\psi(t)$ defined on $[1, \infty)$ and satisfying
$\lim_{t\rightarrow\infty}\psi(t)=0$.
Following Stepanets (see, e.g., \cite{Stepanets1}), for every $\psi\in{\mathfrak M}$
we consider the characteristics
\begin{equation*}
\eta(t)=\eta(\psi;t):=\psi^{-1}\left(\psi(t)/2\right), \qquad
\mu(t)=\mu(\psi;t):=\frac{t}{\eta(t)-t},
\end{equation*}
where $\psi^{-1}$ is the inverse function of $\psi$, and set
\begin{equation*}
\mathfrak{M}_{C}:=\left\{\psi\in \mathfrak{M}: \ K_{1}\leq\mu(\psi;t)\leq K_{2}\ \text{for all } t\geq1\right\},
\end{equation*}
where $0<K_{1}\leq K_{2}$ are constants (depending on $\psi$).

By $\Theta_{d}$ we denote the set of nonincreasing functions $\psi(t)$ for
which there exists a constant $\alpha>d$ such that the function
$t^{\alpha}\psi(t)$ almost decreases, i.e., there exists a positive constant
$K$ such that $t_{1}^{\alpha}\psi(t_{1})\leq K t_{2}^{\alpha}\psi(t_{2})$ for
all $1\leq t_{2}\leq t_{1}$.

\subsection{Function spaces on \texorpdfstring{$\mathbb{S}^{d}$}{the sphere} and the worst-case error}\label{classes}

The Sobolev space $\mathbb{H}^{s}(\mathbb{S}^{d})$, $s\geq 0$, consists of all
functions $f\in L_{2}(\mathbb{S}^{d})$ with finite norm
\begin{equation}\label{normSobolev}
\|f\|_{\mathbb{H}^{s}}=\bigg(\sum\limits_{\ell=0}^{\infty}\sum\limits_{k=1}^{Z(d,\ell)}
\frac{1}{a_{\ell}^{(s)}}\, |\hat{f}_{\ell,k}|^{2}\bigg)^{\frac{1}{2}},
\end{equation}
where $(a_{\ell}^{(s)})_{\ell}$ is a sequence of positive real numbers such that
$a_{\ell}^{(s)} \asymp (1+\ell)^{-2s}$, and the Laplace--Fourier coefficients are
given by
\begin{equation*}
  \hat{f}_{\ell,k}:=(f,Y_{\ell,k}^{(d)})_{\mathbb{S}^{d}}=
  \int_{\mathbb{S}^{d}}f(\mathbf{x})Y_{\ell,k}^{(d)}(\mathbf{x})\,
  d\sigma_{d}(\mathbf{x}).
\end{equation*}

The reproducing kernel $K^{(s)}$ of $\mathbb{H}^{s}(\mathbb{S}^{d})$ is given by
\begin{equation}\label{kernel_Hs}
K^{(s)}(\mathbf{x},\mathbf{y})
=\sum\limits_{\ell=0}^{\infty} a_{\ell}^{(s)} Z(d,\ell)
 P_{\ell}^{(d)}(\langle\mathbf{x},\mathbf{y}\rangle).
\end{equation}
For the particular choice $a_{\ell}^{(s)} = (1+\ell)^{-2s}$ this kernel is denoted
by $K^{(s)}_{\mathrm{can}}$ and is called the canonical kernel for
$\mathbb{H}^{s}(\mathbb{S}^{d})$ (see \cite{Brauchart-Saff-Sloan+2014:qmc_designs}).

For $s>\frac{d}{2}$ the space $\mathbb{H}^{s}(\mathbb{S}^{d})$ is embedded into
the space of continuous functions $C(\mathbb{S}^{d})$. This implies that point
evaluation in $\mathbb{H}^{s}(\mathbb{S}^{d})$, $s>\frac{d}{2}$, is bounded, and
hence $\mathbb{H}^{s}(\mathbb{S}^{d})$ is a reproducing kernel Hilbert space.

We define the generalized Sobolev space $\mathbb{H}^{\psi}_{d}(\mathbb{S}^{d})$ as
the space of all functions $f\in L_{2}(\mathbb{S}^{d})$ with finite norm
\begin{equation}\label{normSobolev_psi}
\|f\|_{\mathbb{H}^{\psi}_{d}}=\bigg(\sum\limits_{\ell=0}^{\infty}\sum\limits_{k=1}^{Z(d,\ell)}
\frac{1}{\psi(\ell)}\,|\hat{f}_{\ell,k}|^{2}\bigg)^{\frac{1}{2}}, \qquad \psi(\ell)>0,
\end{equation}
and the corresponding inner product
\begin{equation*}
(f,g)_{\mathbb{H}^{\psi}_{d}}=\sum\limits_{\ell=0}^{\infty}\sum\limits_{k=1}^{Z(d,\ell)}
\psi(\ell)^{-1}\hat{f}_{\ell,k}\hat{g}_{\ell,k}.
\end{equation*}

If $\sum_{\ell=0}^{\infty}\psi(\ell)Z(d,\ell)<\infty$, then the space
$\mathbb{H}^{\psi}_{d}(\mathbb{S}^{d})$ is embedded into $C(\mathbb{S}^{d})$.
Indeed, for $f\in\mathbb{H}^{\psi}_{d}(\mathbb{S}^{d})$ the Cauchy--Schwarz
inequality and the addition theorem imply
\begin{align*}
\sup\limits_{\mathbf{x}\in\mathbb{S}^{d}}|f(\mathbf{x})|&=
\sup\limits_{\mathbf{x}\in\mathbb{S}^{d}}\left|
\sum\limits_{\ell=0}^{\infty}\sum\limits_{k=1}^{Z(d,\ell)}\hat{f}_{\ell,k}Y_{\ell,k}^{(d)}(\mathbf{x})
\right| \\
&=\sup\limits_{\mathbf{x}\in\mathbb{S}^{d}}\left|
\sum\limits_{\ell=0}^{\infty}\sum\limits_{k=1}^{Z(d,\ell)}\left(\psi(\ell)^{-\frac{1}{2}}\hat{f}_{\ell,k}\right)
\left( \psi(\ell)^{\frac{1}{2}}Y_{\ell,k}^{(d)}(\mathbf{x})\right)
\right|  \\
&\leq
\left(\sum\limits_{\ell=0}^{\infty}\sum\limits_{k=1}^{Z(d,\ell)}\psi(\ell)^{-1}|\hat{f}_{\ell,k}|^{2}\right)^{\frac{1}{2}}
\sup\limits_{\mathbf{x}\in\mathbb{S}^{d}}\left(\sum\limits_{\ell=0}^{\infty}\sum\limits_{k=1}^{Z(d,\ell)}\psi(\ell)|Y_{\ell,k}^{(d)}(\mathbf{x})|^{2}\right)^{\frac{1}{2}}
\\
&=\|f\|_{\mathbb{H}^{\psi}_{d}}\left(\sum\limits_{\ell=0}^{\infty}\psi(\ell)Z(d,\ell)\right)^{\frac{1}{2}}
= C_{\psi,d}\|f\|_{\mathbb{H}^{\psi}_{d}}<\infty.
\end{align*}
Note that for $\psi\in \Theta_{d}$ the condition
$\sum_{\ell=0}^{\infty}\psi(\ell)Z(d,\ell)<\infty$ holds.

The embedding into $C(\mathbb{S}^{d})$ implies that point evaluation in
$\mathbb{H}^{\psi}_{d}(\mathbb{S}^{d})$ is bounded, and consequently
$\mathbb{H}^{\psi}_{d}(\mathbb{S}^{d})$ is a reproducing kernel Hilbert space.
Its reproducing kernel $K_{d}^{\psi}$ is given by
\begin{equation}\label{kernel}
K_{d}^{\psi}(\mathbf{x},\mathbf{y})
=\sum\limits_{\ell=0}^{\infty}\psi(\ell) Z(d,\ell)
 P_{\ell}^{(d)}(\langle\mathbf{x},\mathbf{y}\rangle).
\end{equation}
It is easily verified that $K_{d}^{\psi}$ defined by \eqref{kernel} has the
reproducing kernel properties. This kernel is also zonal:
$K_{d}^{\psi}(\mathbf{x},\mathbf{y})$ depends only on the inner product
$\langle\mathbf{x},\mathbf{y}\rangle$.

The worst-case error in $\mathbb{H}^{\psi}_{d}(\mathbb{S}^{d})$ can be
expressed as (see, e.g., \cite{Brauchart-Saff-Sloan+2014:qmc_designs})
\begin{equation}\label{wceKernelHs}
\mathrm{wce}(Q[X_{N},\omega];\mathbb{H}^{\psi}_{d}(\mathbb{S}^{d}))^{2}=\sum\limits_{i,j=1}^{N}\omega_{i}\omega_{j}\tilde{K}^{\psi}_{d}(\langle\mathbf{x}_{i},\mathbf{x}_{j}\rangle),
\end{equation}
where $\tilde{K}^{\psi}_{d}(t):={K}^{\psi}_{d}(t)-\psi(0)$.

\section{Upper estimates for the worst-case error in \texorpdfstring{$\mathbb{H}^{\psi}_{d}(\mathbb{S}^{d})$}{generalized Sobolev spaces}}\label{upper_results}

\begin{definition}[{\cite{Delsarte-Goethals-Seidel1977:spherical_designs}}]\label{def1}
  A spherical $t$-design is a finite subset $X_{N}\subset \mathbb{S}^{d}$ with
  the characterizing property that the equal-weight integration rule with nodes
  from $X_{N}$ integrates all polynomials $p$ of degree $\leq t$ exactly,
  that is,
\begin{equation*}
  \frac{1}{N}\sum\limits_{\mathbf{x}\in X_{N}}p(\mathbf{x})=
  \int_{\mathbb{S}^{d}}p(\mathbf{x})\,d\sigma_{d}(\mathbf{x}), \quad
  \deg(p)\leq t.
\end{equation*}
Here $N$ is the number of points of the spherical design.
\end{definition}

A sequence of $N$-point sets
$X_{N}=\{\mathbf{x}_{1},\ldots, \mathbf{x}_{N}\}$ is called
well-separated if there exists a positive constant $c_{0}$ such that
\begin{equation}\label{condiii}
  \min\limits_{i\neq j}|\mathbf{x}_{i}- \mathbf{x}_{j}|>
  \frac{c_{0}}{N^{\frac{1}{d}}}.
\end{equation}

The concept of a spherical $t$-design was introduced by Delsarte, Goethals and
Seidel \cite{Delsarte-Goethals-Seidel1977:spherical_designs}, who proved that
the number of points of a $t$-design must satisfy $N\geq C_{d}t^{d}$ for a
positive constant $C_{d}$.

Bondarenko, Radchenko and Viazovska \cite{Bondarenko-Radchenko-Viazovska2013}
proved that spherical $t$-designs with $N\asymp t^{d}$ points always exist, and
later \cite{Bondarenko-Radchenko-Viazovska2015:well_separated} they showed that
well-separated spherical $t$-designs with $N\asymp t^{d}$ points always exist.
Therefore, in this section we always assume that $N=N(t)\asymp t^{d}$ for any
spherical $t$-design. Then
\begin{equation*}
\frac{1}{N^{2}}\sum\limits_{i=1}^{N}\sum\limits_{j=1}^{N}
P_{\ell}^{(d)}(\langle\mathbf{x}_{i},\mathbf{x}_{j}\rangle)=0
\quad\text{for }\ell=1,\ldots,t.
\end{equation*}
Thus, for such sequences, formula \eqref{wceKernelHs} for $Q[X_{N(t)}]$ simplifies to
\begin{equation}\label{wceTdesign}
\mathrm{wce}(Q[X_{N(t)}];\mathbb{H}^{\psi}_{d}(\mathbb{S}^{d}))^{2}
=\frac{1}{N^{2}}\sum\limits_{i,j=1}^{N}\sum\limits_{\ell=t+1}^{\infty}\psi(\ell)Z(d,\ell)
 P_{\ell}^{(d)}(\langle\mathbf{x}_{i},\mathbf{x}_{j}\rangle).
\end{equation}

By a spherical cap $S(\mathbf{x}; \varphi)$ with center $\mathbf{x}$ and angular
radius $\varphi$ we mean
\begin{equation*}
 S(\mathbf{x}; \varphi):=\big\{\mathbf{y}\in \mathbb{S}^{d} : \langle\mathbf{x},\mathbf{y}\rangle\geq \cos\varphi \big\}.
\end{equation*}
The normalized surface area of a spherical cap is
\begin{equation}\label{capArea}
|S(\mathbf{x}; \varphi)|=\frac{\Gamma((d+1)/2)}{\sqrt{\pi}\,\Gamma(d/2)}
\int\limits_{\cos\varphi}^{1}(1-t^{2})^{\frac{d}{2}-1}\,dt
\asymp(1-\cos\varphi)^{\frac{d}{2}} \quad\text{as } \varphi\rightarrow 0.
\end{equation}
Here and in the rest of the paper we use $|S|$ as a shorthand for $\sigma_{d}(S)$,
$S\subset\mathbb{S}^{d}$.

\begin{definition}[Property (R), {\cite{Brauchart-Hesse2007:numerical_integration}}]\label{defR}
  A sequence $(Q[X_{N(t)},\omega])_{t\in\mathbb{N}}$ of numerical integration
  rules $Q[X_{N(t)},\omega]$ that integrate all spherical polynomials of
  degree $\leq t$ exactly, that is,
\begin{equation*}
  \sum\limits_{j=1}^{N(t)}\omega_{j}p(\mathbf{x}_{j})=
  \int\limits_{\mathbb{S}^{d}}p(\mathbf{x})\,d\sigma_{d}(\mathbf{x}), \quad
  \deg(p)\leq t,
\end{equation*}
is said to have property (R) (or to be ``quadrature regular'') if there
exist positive numbers $c_{1}$ and $c_{2}$ independent of $t$, with
$c_{1}\leq\pi/2$, such that for all $t\geq1$ the weights $\omega_{j}$
associated with the nodes $\mathbf{x}_{j}$, $j=1,\ldots,N(t)$, of
$Q[X_{N(t)}, \omega]$ satisfy
\begin{equation}\label{propertyR}
\sum_{\substack{j=1\\ \mathbf{x}_{j} \in S(\mathbf{x};\frac{c_{1}}{t})}}^{N(t)}
|\omega_{j}| \leq c_{2}\Big| S\Big(\mathbf{x};\frac{c_{1}}{t}\Big) \Big|\quad
\forall \mathbf{x}\in \mathbb{S}^{d}.
\end{equation}
\end{definition}
Throughout this section, for brevity, we write $N$ instead of $N(t)$ for the
number of nodes in $X_{N(t)}$.

Reimer \cite{Reimer2000:hyperinterpolation_sphere} showed that every
sequence of positive-weight quadrature rules $Q[X_{N},\omega]$ with
$Q[X_{N},\omega](p)=\mathrm{I}(p)$ for all polynomials $p$ with
$\deg p\leq t$ automatically satisfies property (R) with positive constants
$c_{1}$ and $c_{2}$ depending only on $d$.

Note that a well-separated sequence $X_{N}$ of numerical integration rules with
equal weights $\omega_{i}=\frac{1}{N}$ satisfies property (R), but not
conversely. Indeed, inequality \eqref{condiii} implies that for all
$\mathbf{x}_{i}, \mathbf{x}_{j} \in X_{N}$, $i\neq j$,
$\langle\mathbf{x}_{i}, \mathbf{x}_{j}\rangle<1-\frac{c^{2}_{0}}{2N^{2/d}}$.
Thus the spherical cap
$S\big(\mathbf{x}_{i};\arccos\big(1-\frac{c^{2}_{0}}{2N^{2/d}}\big)\big)$
contains no points of $X_{N}$ in its interior except $\mathbf{x}_{i}$.

Consequently, every spherical cap
$S\big(\mathbf{x}; \arccos\big(1-\frac{c^{2}_{0}}{2N^{2/d}}\big)\big)$
contains at most one point of $X_{N}$ in its interior, so
$S(\mathbf{x};\frac{c_{1}}{t})$ contains at most
$\big| S(\mathbf{x};\frac{c_{1}}{t}) \big| \big/
\big|S\big(\mathbf{x};\arccos\big(1-\frac{c^{2}_{0}}{2N^{2/d}}\big)\big) \big|$
points. Furthermore,
$N\big|S\big(\mathbf{x}; \arccos\big(1-\frac{c^{2}_{0}}{2N^{2/d}}\big)\big)\big|\gg1$ by
\eqref{capArea}. From this we deduce the estimate
\begin{equation*}
\frac{1}{N}  \# \Big\{ \mathbf{x}_{j}\in X_{N}
\cap S\Big(\mathbf{x};\frac{c_{1}}{t}\Big)\Big\}
 \leq
 \frac{1}{N}\frac{\Big| S\Big(\mathbf{x};\frac{c_{1}}{t}\Big) \Big|}
 {\Big|S\Big(\mathbf{x};\arccos\Big(1-\frac{c^{2}_{0}}
   {2N^{2/d}}\Big)\Big) \Big|}\ll
  \Big| S\Big(\mathbf{x};\frac{c_{1}}{t}\Big) \Big|.
\end{equation*}

\begin{theorem}\label{theoremWorstCaseUpperLabel}
Let $d\geq2$ and $\psi\in \mathfrak{M}_{C} \cap \Theta_{d}$, and let the numerical
integration rule $Q[X_{N(t)},\omega]$ integrate all spherical polynomials of
degree $\leq t$ exactly and have property (R).
Then there exists a positive constant $C_{d,\psi}$ such that
\begin{equation}\label{theoremWorstCaseWeightsUpper}
 \mathrm{wce}(Q[X_{N},\omega];\mathbb{H}^{\psi}_{d}(\mathbb{S}^{d}))
  \leq C_{d,\psi}\,\psi^{\frac{1}{2}}( t ).
\end{equation}
The constant $C_{d,\psi}$ depends only on $d$ and $\psi$; it is
independent of the rule $Q[X_{N},\omega]$ and of the number $N$ of nodes.
\end{theorem}

\begin{proof}[Proof of Theorem~\ref{theoremWorstCaseUpperLabel}]
Using the exactness of $Q[X_{N},\omega]$ for polynomials of degree $\leq t$ and
Abel summation, we obtain
\begin{align}
  \mathrm{wce}(Q[X_{N},\omega];\mathbb{H}^{\psi}_{d}(\mathbb{S}^{d}))^{2}&=\sum\limits_{i,j=1}^{N}\omega_{i}\omega_{j}\sum\limits_{\ell=t+1}^{\infty}\psi(\ell)Z(d,\ell)
  P_{\ell}^{(d)}(\langle\mathbf{x}_{i},\mathbf{x}_{j}\rangle)\notag\\
  &=\sum\limits_{i,j=1}^{N}\omega_{i}\omega_{j}\sum\limits_{\ell=t+1}^{\infty}\Delta \psi(\ell)\sum\limits_{k=0}^{\ell}Z(d,k)
 P_{k}^{(d)}(\langle\mathbf{x}_{i},\mathbf{x}_{j}\rangle) \notag\\
 &\quad-\psi(t+1)\sum\limits_{k=0}^{t}Z(d,k)
 \sum\limits_{i,j=1}^{N}\omega_{i}\omega_{j}P_{k}^{(d)}(\langle\mathbf{x}_{i},\mathbf{x}_{j}\rangle), \label{for112}
\end{align}
where $\Delta a_{\ell}:=a_{\ell}-a_{\ell+1}$.

Here and in what follows we use the fact that for all $k,\ell\in\mathbb{N}_{0}$
\begin{equation}\label{positKernel}
\sum\limits_{i,j=1}^{N}
\omega_{i}\omega_{j}
\mathcal{P}_{\ell}^{(\frac{d}{2}-1+k, \frac{d}{2}-1)}(\langle\mathbf{x}_{i},\mathbf{x}_{j}\rangle)\geq 0,
\end{equation}
which follows from the positivity of all coefficients in \eqref{ChristoffelDarbu1}
and \eqref{ChristoffelDarbu2} and from the fact that $P_{\ell}^{(d)}$
is a positive definite function in the sense of Schoenberg
\cite{Schoenberg1942PositiveDefinite}.

We also need the fact that for $\psi\in \mathfrak{M}_{C}$ there exists a positive
constant $K_{1}$ such that
\begin{equation}\label{psiDerivative}
|\psi'(x)|\leq K_{1}\frac{\psi(x)}{x}.
\end{equation}
From \eqref{psiDerivative} it immediately follows that
\begin{equation}\label{psiDifference}
\Delta\psi(k)\leq K_{2}\frac{\psi(k)}{k}.
\end{equation}

From \eqref{for112}, \eqref{positKernel} and \eqref{psiDifference} we obtain the upper estimate
\begin{align}\label{f1}
  \mathrm{wce}(Q[X_{N},\omega];\mathbb{H}^{\psi}_{d}(\mathbb{S}^{d}))^{2}
&\leq \sum\limits_{i,j=1}^{N}\omega_{i}\omega_{j} \sum\limits_{\ell=t+1}^{\infty}\Delta \psi(\ell)\sum\limits_{k=0}^{\ell}Z(d,k)
 P_{k}^{(d)}(\langle\mathbf{x}_{i},\mathbf{x}_{j}\rangle) \notag \\
 &\ll \sum\limits_{i,j=1}^{N}\omega_{i}\omega_{j} \sum\limits_{\ell=t+1}^{\infty} \frac{\psi(\ell)}{\ell}\sum\limits_{k=0}^{\ell}Z(d,k)
 P_{k}^{(d)}(\langle\mathbf{x}_{i},\mathbf{x}_{j}\rangle).
\end{align}

Using \eqref{psiDerivative} again, we note that for $r\in \mathbb{N}$
\begin{align}\label{psiDiff}
 \frac{\psi(k)}{k^{r}}-  \frac{\psi(k+1)}{(k+1)^{r}} &=
  \frac{\psi(k)\big((k+1)^{r}-k^{r}\big)+k^{r}\big(\psi(k)-\psi(k+1)\big) }{(k+1)^{r}k^{r}}
 \notag \\
 &=
\frac{r\psi(k)\theta_{1}^{r-1}-\psi'(\theta_{2})k^{r} }{(k+1)^{r}k^{r}}
 \ll
 \frac{ \psi(k)}{k^{r+1}}, \qquad k\leq \theta_{1}, \theta_{2}\leq k+1.
\end{align}

Applying the Abel transform and formulas \eqref{ChristoffelDarbu1} and
\eqref{ChristoffelDarbu2} $K$ times, and using positive definiteness at every
step, we arrive at
\begin{align}\label{fK}
  & \sum\limits_{i,j=1}^{N}\omega_{i}\omega_{j} \sum\limits_{\ell=t+1}^{\infty} \frac{\psi(\ell)}{\ell}\sum\limits_{k=0}^{\ell}Z(d,k)
 P_{k}^{(d)}(\langle\mathbf{x}_{i},\mathbf{x}_{j}\rangle) \notag \\
 &\quad=\sum\limits_{i,j=1}^{N}\omega_{i}\omega_{j}\sum\limits_{\ell=t+1}^{\infty} \frac{\psi(\ell)}{\ell}
\frac{(d)_{\ell}}{(d/2)_{\ell}} \mathcal{P}_{\ell}^{(\frac{d}{2},\frac{d}{2}-1)}(\langle\mathbf{x}_{i},\mathbf{x}_{j}\rangle)  \notag \\
&\quad\ll \sum\limits_{i,j=1}^{N}\omega_{i}\omega_{j}\sum\limits_{\ell=t+1}^{\infty}\Delta\left( \frac{\psi(\ell)}{\ell^{2}}  \right) \sum\limits_{k=0}^{\ell}
(2k+d)\frac{(d)_{k}}{(d/2)_{k}} \mathcal{P}_{k}^{(\frac{d}{2},\frac{d}{2}-1)}(\langle\mathbf{x}_{i},\mathbf{x}_{j}\rangle) \notag \\
&\quad\ll \sum\limits_{i,j=1}^{N}\omega_{i}\omega_{j}\sum\limits_{\ell=t+1}^{\infty} \frac{\psi(\ell)}{\ell^{3}}
\frac{(d+1)_{\ell}}{(d/2)_{\ell}} \mathcal{P}_{\ell}^{(\frac{d}{2}+1,\frac{d}{2}-1)}(\langle\mathbf{x}_{i},\mathbf{x}_{j}\rangle) \notag \\
&\quad\ll \cdots \ll \sum\limits_{i,j=1}^{N}\omega_{i}\omega_{j}\sum\limits_{\ell=t+1}^{\infty} \frac{\psi(\ell)}{\ell^{2K-1}}
\frac{(d+K-1)_{\ell}}{(d/2)_{\ell}} \mathcal{P}_{\ell}^{(\frac{d}{2}+K-1,\frac{d}{2}-1)}(\langle\mathbf{x}_{i},\mathbf{x}_{j}\rangle).
\end{align}

From \eqref{Pochhammer} and \eqref{gamma} we get
\begin{equation}\label{gammaTh}
\frac{(d+K-1)_{\ell}}{(d/2)_{\ell}}=\frac{\Gamma\big(\frac{d}{2}\big)}{\Gamma(d+K-1)}
\frac{\Gamma(d+K-1+\ell)}{\Gamma\big(\frac{d}{2}+\ell\big)}\sim
\frac{\Gamma\big(\frac{d}{2}\big)}{\Gamma(d+K-1)}\ell^{\frac{d}{2}+K-1}.
\end{equation}
Relations \eqref{f1}, \eqref{fK} and \eqref{gammaTh} yield
\begin{equation}\label{form1}
    \mathrm{wce}(Q[X_{N},\omega];\mathbb{H}^{\psi}_{d}(\mathbb{S}^{d}))^{2}
   \ll
  \sum\limits_{i,j=1}^{N}\omega_{i}\omega_{j}\sum\limits_{\ell=t+1}^{\infty}\psi(\ell)
\ell^{\frac{d}{2}-K}
 \mathcal{P}_{\ell}^{(\frac{d}{2}+K-1,\frac{d}{2}-1)}(\langle\mathbf{x}_{i},\mathbf{x}_{j}\rangle).
\end{equation}

For each $j\in\{1,\ldots,N\}$ we divide the sphere $\mathbb{S}^{d}$ into an
upper hemisphere $H_{j}^{+}$ with ``north pole'' $\mathbf{x}_{j}$ and a lower
hemisphere $H_{j}^{-}$:
\begin{equation*}
H_{j}^{+}:=\big\{\mathbf{x}\in\mathbb{S}^{d}:\langle\mathbf{x}_{j},\mathbf{x}\rangle\geq0 \big\}, \qquad
H_{j}^{-}:=\mathbb{S}^{d}\setminus H_{j}^{+}.
\end{equation*}
With the help of the regularity property \eqref{propertyR} we obtain
\begin{multline}\label{aa}
\left|\sum\limits_{i,j=1}^{N}\omega_{i}\omega_{j}\sum\limits_{\ell=t+1}^{\infty}\psi(\ell)
\ell^{\frac{d}{2}-K}
 \mathcal{P}_{\ell}^{(\frac{d}{2}+K-1,\frac{d}{2}-1)}(\langle\mathbf{x}_{i},\mathbf{x}_{j}\rangle) \right| \\
\ll \left| \sum\limits_{j=1}^{N}\omega_{j}
\sum_{\substack{i=1\\ \mathbf{x}_{i}\in H_{j}^{\pm}\setminus S(\pm\mathbf{x}_{j};\frac{c_{1}}{t})}}^{N} \omega_{i}
\sum\limits_{\ell=t+1}^{\infty}\psi(\ell)
\ell^{\frac{d}{2}-K}
 \mathcal{P}_{\ell}^{(\frac{d}{2}+K-1,\frac{d}{2}-1)}(\langle\mathbf{x}_{i},\mathbf{x}_{j}\rangle) \right|
   \\
+\left| t^{-d} \sum\limits_{\ell=t+1}^{\infty}\psi(\ell)
\ell^{\frac{d}{2}-K}
 \mathcal{P}_{\ell}^{(\frac{d}{2}+K-1, \frac{d}{2}-1)}(1) \right| .
\end{multline}

Using formula \eqref{JacobiMax} and taking into account that $\psi\in \Theta_{d}$
(with $\alpha=d+\varepsilon$, $\varepsilon>0$), we get
\begin{align}\label{fff}
 t^{-d}
\sum\limits_{\ell=t+1}^{\infty}\psi(\ell)
\ell^{\frac{d}{2}-K}
 \mathcal{P}_{\ell}^{(\frac{d}{2}+K-1,\frac{d}{2}-1)}(1)&\ll
   t^{-d}
\sum\limits_{\ell=t+1}^{\infty}\psi(\ell)
\ell^{d-1} \notag \\
&\ll
 t^{-d} \psi(t+1)(t+1)^{d+\varepsilon}
\sum\limits_{\ell=t+1}^{\infty}
\ell^{-1-\varepsilon} \ll \psi(t).
\end{align}

Let us now show that the following estimate holds:
\begin{equation}\label{reminder}
\left|
 \sum\limits_{j=1}^{N}\omega_{j}
\sum_{\substack{i=1\\ \mathbf{x}_{i}\in H_{j}^{\pm}\setminus S(\pm\mathbf{x}_{j};\frac{c_{1}}{t})}}^{N} \omega_{i}
\sum\limits_{\ell=t+1}^{\infty}\psi(\ell)\ell^{\frac{d}{2}-K}
 \mathcal{P}_{\ell}^{(\frac{d}{2}+K-1, \frac{d}{2}-1)}(\langle\mathbf{x}_{i},\mathbf{x}_{j}\rangle)\right|
\ll \psi( t ).
\end{equation}

By \eqref{JacobiIneq}, for $0<\theta<\pi$,
\begin{equation}\label{JacobiD}
|\mathcal{P}_{\ell}^{(\frac{d}{2}+K-1, \frac{d}{2}-1)}(\cos \theta)|\ll\ell^{-\frac{1}{2}}(\sin\theta)^{-\frac{d}{2}-K+\frac{1}{2}}+
 \ell^{-\frac{3}{2}}(\sin\theta)^{-\frac{d}{2}-K-\frac{1}{2}}.
\end{equation}
Then, since $\psi\in\Theta_{d}$,
\begin{align*}
&\Big|\sum\limits_{\ell=t+1}^{\infty}\psi(\ell) \ell^{\frac{d}{2}-K}
 \mathcal{P}_{\ell}^{(\frac{d}{2}+K-1, \frac{d}{2}-1)}(\cos\theta)\Big|\\
&\quad\ll(\sin\theta)^{-\frac{d}{2}-K+\frac{1}{2}}\sum\limits_{\ell=t+1}^{\infty}\psi(\ell)
\ell^{\frac{d}{2}-K-\frac{1}{2}}
+
(\sin\theta)^{-\frac{d}{2}-K-\frac{1}{2}}\sum\limits_{\ell=t+1}^{\infty}\psi(\ell)\ell^{\frac{d}{2}-K-\frac{3}{2}}  \\
&\quad\ll
(\sin\theta)^{-\frac{d}{2}-K+\frac{1}{2}} \psi(t)t^{\frac{d}{2}} \sum\limits_{\ell=t+1}^{\infty}
\ell^{-K-\frac{1}{2}}
+
(\sin\theta)^{-\frac{d}{2}-K-\frac{1}{2}} \psi(t) t^{\frac{d}{2}} \sum\limits_{\ell=t+1}^{\infty}
 \ell^{-K-\frac{3}{2}} \\
&\quad\ll
 (\sin\theta)^{-\frac{d}{2}-K+\frac{1}{2}} \psi(t)\,t^{\frac{d}{2}-K+\frac{1}{2}}
+
(\sin\theta)^{-\frac{d}{2}-K-\frac{1}{2}} \psi(t)\, t^{\frac{d}{2}-K-\frac{1}{2}}.
\end{align*}

We define $\theta_{ij}^{\pm}\in[0,\pi]$ by
$\cos \theta_{ij}^{\pm}:=\langle\mathbf{x}_{i},\pm\mathbf{x}_{j}\rangle$. Then
$\sin \theta_{ij}^{+}=\sin \theta_{ij}^{-}$, and therefore
\begin{align}
&\left |
 \sum\limits_{j=1}^{N}\omega_{j}
\sum_{\substack{i=1\\ \mathbf{x}_{i}\in H_{j}^{\pm}\setminus S(\pm\mathbf{x}_{j};\frac{c_{1}}{t})}}^{N} \omega_{i}
\sum\limits_{\ell=t+1}^{\infty}\psi(\ell)\ell^{\frac{d}{2}-K}
 \mathcal{P}_{\ell}^{(\frac{d}{2}+K-1, \frac{d}{2}-1)}(\langle\mathbf{x}_{i},\mathbf{x}_{j}\rangle)\right | \notag \\
&\quad\ll
t^{\frac{d}{2}-K+\frac{1}{2}}\psi(t)
 \sum\limits_{j=1}^{N}\omega_{j}
\sum_{\substack{i=1\\ \mathbf{x}_{i}\in H_{j}^{\pm}\setminus S(\pm\mathbf{x}_{j};\frac{c_{1}}{t})}}^{N} \omega_{i}
(\sin\theta_{ij}^{\pm})^{-\frac{d}{2}-K+\frac{1}{2}}\notag  \\ \label{for10}
&\qquad +t^{\frac{d}{2}-K-\frac{1}{2}}\psi(t)
 \sum\limits_{j=1}^{N}\omega_{j}
\sum_{\substack{i=1\\ \mathbf{x}_{i}\in H_{j}^{\pm}\setminus S(\pm\mathbf{x}_{j};\frac{c_{1}}{t})}}^{N} \omega_{i}(\sin\theta_{ij}^{\pm})^{-\frac{d}{2}-K-\frac{1}{2}}.
\end{align}

From \cite[(3.30) and (3.33)]{Brauchart-Hesse2007:numerical_integration} it
follows that
\begin{equation}\label{BrauchartHesse}
 \sum\limits_{j=1}^{N}\omega_{j}
\sum_{\substack{i=1\\ \mathbf{x}_{i}\in H_{j}^{\pm}\setminus S(\pm\mathbf{x}_{j};\frac{c_{1}}{n})}}^{N} \omega_{i}
  (\sin\theta_{ij}^{\pm})^{-\frac{d}{2}+\frac{1}{2}-k-L}
 \ll 1+n^{L+k-\frac{d+1}{2}}, \quad k=0,1,\ldots, \quad L>\frac{d+1}{2}.
\end{equation}
Choosing $K>\frac{d+1}{2}$ and applying \eqref{BrauchartHesse} with $n=t$, we obtain
\begin{equation}\label{for11}
\sum\limits_{j=1}^{N}\omega_{j}
\sum_{\substack{i=1\\ \mathbf{x}_{i}\in H_{j}^{\pm}\setminus S(\pm\mathbf{x}_{j};\frac{c_{1}}{t})}}^{N} \omega_{i}
(\sin\theta_{ij}^{\pm})^{-\frac{d}{2}-K\pm\frac{1}{2}}
 \ll 1+t^{K-\frac{d}{2}\mp\frac{1}{2}}\ll t^{K-\frac{d}{2}\mp\frac{1}{2}}.
\end{equation}
Formulas \eqref{for10} and \eqref{for11} imply that estimate \eqref{reminder}
holds. Combining \eqref{form1}, \eqref{aa}, \eqref{fff} and \eqref{reminder}, we
obtain
$\mathrm{wce}(Q[X_{N},\omega];\mathbb{H}^{\psi}_{d}(\mathbb{S}^{d}))^{2}\ll\psi(t)$,
which is \eqref{theoremWorstCaseWeightsUpper}.
\end{proof}

\section{Lower estimates for the worst-case error in \texorpdfstring{$\mathbb{H}^{\psi}_{d}(\mathbb{S}^{d})$}{generalized Sobolev spaces}}\label{lower_results}

\begin{theorem}\label{theoremLowerBoundLabel}
Let $d\geq2$ and $\psi\in  \Theta_{d}$, and let $Q[X_{N},\omega]$
be an arbitrary $N$-point quadrature rule. Then there exists a positive
constant $C_{d,\psi}$ such that
\begin{equation}\label{theoremLowerBoundWeights}
  \mathrm{wce}(Q[X_{N},\omega];\mathbb{H}^{\psi}_{d}(\mathbb{S}^{d}))
  \geq C_{d,\psi}\,\psi^{\frac{1}{2}}\big( N^{\frac{1}{d}} \big).
\end{equation}
The constant $C_{d,\psi}$ depends only on $d$ and $\psi$; it is
independent of the rule $Q[X_{N},\omega]$ and of the number $N$ of nodes.
\end{theorem}

Before giving the proof of Theorem~\ref{theoremLowerBoundLabel}, we state a
packing result due to Hesse.

\begin{proposition}[{\cite[Lemma~1]{Hesse2006:lower_cubature}}]\label{stat1}
Let $d\geq2$. Then there exist constants $\tilde{c}_{1}>0$ and $\tilde{c}_{2}\geq 1$
depending only on $d$ such that for any $N\in\mathbb{N}$ there exist
$N_{0}$ points $\mathbf{y}_{1},\ldots,\mathbf{y}_{N_{0}}$ on $\mathbb{S}^{d}$ and an
angle $\beta_{N}$ with
\begin{equation*}
\beta_{N}=\tilde{c}_{1}(2N)^{-\frac{1}{d}},\qquad
2N\leq N_{0}\leq \tilde{c}_{2}\,2N,
\end{equation*}
such that the caps $S(\mathbf{y}_{i}; \beta_{N})$, $i=1,\ldots,N_{0}$, form a
packing of $\mathbb{S}^{d}$ (that is, $S(\mathbf{y}_{i}; \beta_{N})$ and
$S(\mathbf{y}_{j}; \beta_{N})$ with $i\neq j$ touch at most at their
boundaries).
\end{proposition}

Since we consider packings with $2N\geq 2$ caps in Proposition~\ref{stat1}, the
angle $\beta_{N}$ is at most $\frac{\pi}{2}$ (which is attained for a
packing with two caps with opposite centers).

\begin{proof}[Proof of Theorem~\ref{theoremLowerBoundLabel}]
To prove the lower bound we use the same ``fooling'' function as in
\cite{Hesse2006:lower_cubature}, that is, a function that vanishes at all nodes
of the quadrature rule $Q[X_{N},\omega]$ but has a large integral and a small norm.

First, we fix a function $\Phi\in C^{\infty}(\mathbb{R})$ with the following properties:
(i) $\Phi(t)\geq 0$ for all $t\in\mathbb{R}$;
(ii) $\max_{t\in\mathbb{R}}\Phi(t)=\Phi(0)=1$;
(iii) $\Phi$ has compact support $\mathrm{supp}(\Phi)=[-1, 1]$.

Proposition~\ref{stat1} guarantees that there exist at least $2N$ spherical caps
$S(\mathbf{y}_{i}; \beta_{N})$ that touch at most at their
boundaries. Consequently, at least $N$ of these caps contain no node of the
quadrature rule in their interior; we relabel them as
$S(\mathbf{y}_{1}; \beta_{N}),\ldots,S(\mathbf{y}_{N}; \beta_{N})$.

We shift and scale the argument of $\Phi$ so that the support of the resulting
function is $[\cos\beta_{N}, \cos\frac{\beta_{N}}{2}]$:
\begin{equation*}
 \Phi_{N}(t):=\Phi\bigg(\frac{2t-(\cos\frac{\beta_{N}}{2}+\cos\beta_{N})}{2\sin\frac{3\beta_{N}}{4} \sin\frac{\beta_{N}}{4}} \bigg), \quad t\in\mathbb{R}.
\end{equation*}
We define the ``fooling'' function $f_{N}\in C^{\infty}(\mathbb{S}^{d})$ by
\begin{equation*}
f_{N}(\mathbf{x}):=\sum\limits_{i=1}^{N}\Phi_{N}(\langle\mathbf{x},\mathbf{y}_{i}\rangle), \quad \mathbf{x}\in \mathbb{S}^{d}.
\end{equation*}

In \cite{Hesse2006:lower_cubature} it was proved that for all $s\geq0$
\begin{equation}\label{normPhiHs}
\|f_{N}\|_{\mathbb{H}^{s}}\leq C_{s,d}N^{\frac{s}{d}}.
\end{equation}
(For $s=0$ this is immediate, since the summands of $f_{N}$ have disjoint
supports and $0\leq f_{N}\leq 1$.)

The function $f_{N}$ vanishes at all nodes of the quadrature rule, that is,
$Q[X_{N},\omega](f_{N})=0$, and (see \cite[(33)]{Hesse2006:lower_cubature})
\begin{equation*}
 \mathrm{I}(f_{N})\geq c_{d}>0.
\end{equation*}
Hence,
\begin{multline}\label{Q-Int}
 \mathrm{wce}(Q[X_{N},\omega];\mathbb{H}^{\psi}_{d}(\mathbb{S}^{d}))
\geq\bigg|Q[X_{N},\omega]\Big(\frac{f_{N}}{\|f_{N}\|_{\mathbb{H}^{\psi}_{d}}}\Big)-\mathrm{I}\Big(\frac{f_{N}}{\|f_{N}\|_{\mathbb{H}^{\psi}_{d}}}\Big) \bigg|\\
=\frac{\mathrm{I}(f_{N})}{\|f_{N}\|_{\mathbb{H}^{\psi}_{d}}}\gg \frac{1}{\|f_{N}\|_{\mathbb{H}^{\psi}_{d}}}.
\end{multline}

The function $\Phi_{N}$ can be expanded on $[-1, 1]$ into an
$L_{2}([-1,1])$-convergent Laplace series
\begin{equation*}
 \Phi_{N}=\sum\limits_{\ell=0}^{\infty}Z(d,\ell)\Big(\int\limits_{-1}^{1}\Phi_{N}(t)P_{\ell}^{(d)}(t)\,dt \Big)P_{\ell}^{(d)}.
\end{equation*}
Hence,
\begin{equation}\label{fNLegandre}
  f_{N}(\mathbf{x})=\sum\limits_{i=1}^{N}\sum\limits_{\ell=0}^{\infty}Z(d,\ell)\bigg(\int\limits_{-1}^{1}\Phi_{N}(t)P_{\ell}^{(d)}(t)\,dt \bigg)P_{\ell}^{(d)}(\langle\mathbf{x},\mathbf{y}_{i}\rangle).
\end{equation}

By definition \eqref{normSobolev}, representation \eqref{fNLegandre}, the
addition theorem \eqref{additiontheorem} and inequality \eqref{normPhiHs}, we
have the estimate
\begin{equation}\label{normHs}
 \|f_{N}\|^{2}_{\mathbb{H}^{s}}
= \sum\limits_{\ell=0}^{\infty}\bigg(\int\limits_{-1}^{1}\Phi_{N}(t)P_{\ell}^{(d)}(t)\,dt \bigg)^{2}
\left(1+\lambda_{\ell}\right)^{s}
Z(d,\ell)\sum\limits_{i,j=1}^{N} P_{\ell}^{(d)}(\langle\mathbf{y}_{i},\mathbf{y}_{j}\rangle)\ll N^{\frac{2s}{d}},
\end{equation}
which holds for $s\geq0$ by \cite{Hesse2006:lower_cubature}.

The corresponding norm of $f_{N}$ in $\mathbb{H}^{\psi}_{d}(\mathbb{S}^{d})$ has
the form
\begin{multline}\label{normH}
 \|f_{N}\|^{2}_{\mathbb{H}^{\psi}_{d}}
=  \sum\limits_{\ell=0}^{[N^{1/d}]}\bigg(\int\limits_{-1}^{1}\Phi_{N}(t)P_{\ell}^{(d)}(t)\,dt \bigg)^{2}
\frac{1}{\psi(\ell)}
Z(d,\ell)\sum\limits_{i,j=1}^{N} P_{\ell}^{(d)}(\langle\mathbf{y}_{i},\mathbf{y}_{j}\rangle) \\
+ \sum\limits_{\ell=[N^{1/d}]+1}^{\infty}\bigg(\int\limits_{-1}^{1}\Phi_{N}(t)P_{\ell}^{(d)}(t)\,dt \bigg)^{2}
\frac{1}{\psi(\ell)}
Z(d,\ell)\sum\limits_{i,j=1}^{N} P_{\ell}^{(d)}(\langle\mathbf{y}_{i},\mathbf{y}_{j}\rangle).
\end{multline}

Taking into account \eqref{positKernel} and setting $s=0$ in \eqref{normHs}, we
obtain
\begin{equation}\label{normHsEstimateS0}
\sum\limits_{\ell=0}^{[N^{1/d}]}\bigg(\int\limits_{-1}^{1}\Phi_{N}(t)P_{\ell}^{(d)}(t)\,dt \bigg)^{2}
Z(d,\ell)\sum\limits_{i,j=1}^{N} P_{\ell}^{(d)}(\langle\mathbf{y}_{i},\mathbf{y}_{j}\rangle)\ll 1.
\end{equation}
Since $\psi$ is nonincreasing, \eqref{normHsEstimateS0} yields
\begin{multline}\label{ineq1}
\sum\limits_{\ell=0}^{[N^{1/d}]}\bigg(\int\limits_{-1}^{1}\Phi_{N}(t)P_{\ell}^{(d)}(t)\,dt \bigg)^{2}
\frac{1}{\psi(\ell)}
Z(d,\ell)\sum\limits_{i,j=1}^{N} P_{\ell}^{(d)}(\langle\mathbf{y}_{i},\mathbf{y}_{j}\rangle)\\
\leq   \frac{1}{\psi(N^{1/d})}  \sum\limits_{\ell=0}^{[N^{1/d}]}\bigg(\int\limits_{-1}^{1}\Phi_{N}(t)P_{\ell}^{(d)}(t)\,dt \bigg)^{2}
Z(d,\ell)\sum\limits_{i,j=1}^{N} P_{\ell}^{(d)}(\langle\mathbf{y}_{i},\mathbf{y}_{j}\rangle)
\ll   \frac{1}{\psi(N^{1/d})}.
\end{multline}

Let $\alpha=d+\varepsilon$, $\varepsilon>0$, be the exponent from the definition
of $\Theta_{d}$. Setting $s=\frac{d+\varepsilon}{2}$ in \eqref{normHs}, we get
\begin{equation}\label{normHsEstimateSd}
\sum\limits_{\ell=[N^{1/d}]+1}^{\infty}\bigg(\int\limits_{-1}^{1}\Phi_{N}(t)P_{\ell}^{(d)}(t)\,dt \bigg)^{2}
(1+\lambda_{\ell})^{\frac{d+\varepsilon}{2}}
Z(d,\ell)\sum\limits_{i,j=1}^{N} P_{\ell}^{(d)}(\langle\mathbf{y}_{i},\mathbf{y}_{j}\rangle)\ll N^{1+\frac{\varepsilon}{d}}.
\end{equation}
For $\ell>N^{1/d}$ the definition of $\Theta_{d}$ gives
$\frac{1}{\psi(\ell)}\ll\frac{\ell^{d+\varepsilon}}{N^{1+\varepsilon/d}\,\psi(N^{1/d})}
\ll\frac{(1+\lambda_{\ell})^{\frac{d+\varepsilon}{2}}}{N^{1+\varepsilon/d}\,\psi(N^{1/d})}$.
Thus, \eqref{normHsEstimateSd} yields
\begin{multline}\label{ineq2}
  \sum\limits_{\ell=[N^{1/d}]+1}^{\infty}\bigg(\int\limits_{-1}^{1}\Phi_{N}(t)P_{\ell}^{(d)}(t)\,dt \bigg)^{2}
\frac{1}{\psi(\ell)}
Z(d,\ell)\sum\limits_{i,j=1}^{N} P_{\ell}^{(d)}(\langle\mathbf{y}_{i},\mathbf{y}_{j}\rangle)\\
 \ll
 \frac{1}{\psi(N^{1/d})\,N^{1+\frac{\varepsilon}{d}}}
  \sum\limits_{\ell=[N^{1/d}]+1}^{\infty}\bigg(\int\limits_{-1}^{1}\Phi_{N}(t)P_{\ell}^{(d)}(t)\,dt \bigg)^{2}
(1+\lambda_{\ell})^{\frac{d+\varepsilon}{2}}
Z(d,\ell)\sum\limits_{i,j=1}^{N} P_{\ell}^{(d)}(\langle\mathbf{y}_{i},\mathbf{y}_{j}\rangle)\\
\ll  \frac{1}{\psi(N^{1/d})}.
\end{multline}

Estimates \eqref{normH}, \eqref{ineq1} and \eqref{ineq2} imply
\begin{equation}\label{normEstimate}
\|f_{N}\|_{\mathbb{H}^{\psi}_{d}}\ll  \psi^{-\frac{1}{2}}\big(N^{\frac{1}{d}}\big).
\end{equation}
From \eqref{Q-Int} and \eqref{normEstimate} we obtain \eqref{theoremLowerBoundWeights},
and Theorem~\ref{theoremLowerBoundLabel} is proved.
\end{proof}

We remark that, in the case of equal weights, Theorem~\ref{theoremLowerBoundLabel}
can also be obtained directly from the following result of Bilyk and Dai.

\begin{proposition}[{\cite[Theorem~4.2]{Bilyk-Dai2016:geodesic_riesz}}]\label{stat2}
Let $F$ be a zonal function, $F(\mathbf{x},\mathbf{y})=F(\langle\mathbf{x},\mathbf{y}\rangle)$,
$\mathbf{x},\mathbf{y}\in\mathbb{S}^{d}$, continuous on $[-1, 1]$
and of the form
\begin{equation}\label{expansF}
F(\mathbf{x},\mathbf{y})=\sum\limits_{\ell=0}^{\infty}\hat{F}(d,\ell)Z(d,\ell)
 P_{\ell}^{(d)}(\langle\mathbf{x},\mathbf{y}\rangle),
\end{equation}
where $\hat{F}(d,\ell)\geq0$. Then there exist positive constants
$c_{d}$ and $C_{d}$, depending only on $d$ and $F$, such that for any
$N\in\mathbb{N}$ and any set of $N$ points
$X_{N}=\{\mathbf{x}_{1},\ldots, \mathbf{x}_{N}\}\subset\mathbb{S}^{d}$
\begin{equation}\label{theoremDB}
   C_{d}\min\limits_{1\leq \ell\leq c_{d}N^{1/d}}\hat{F}(d,\ell)
   \leq
   \frac{1}{N^{2}}\sum\limits_{j=1}^{N}\sum\limits_{i=1}^{N}F(\langle\mathbf{x}_{i},\mathbf{x}_{j}\rangle)-\hat F(d,0).
\end{equation}
\end{proposition}

Indeed, applying Proposition~\ref{stat2} to $F=\tilde K_{d}^{\psi}$ from
\eqref{wceKernelHs} gives
\begin{equation}\label{form}
\frac{1}{N^{2}}\sum\limits_{i,j=1}^{N}
\sum\limits_{\ell=1}^{\infty} \psi(\ell) Z(d,\ell)
 P_{\ell}^{(d)}(\langle\mathbf{x}_{i},\mathbf{x}_{j}\rangle)
\geq C_{d}\min\limits_{1\leq \ell\leq c_{d}N^{1/d}}\psi(\ell)
  \geq C_{d,\psi}\,\psi\big(N^{\frac{1}{d}} \big),
\end{equation}
which, by \eqref{wceKernelHs}, is \eqref{theoremLowerBoundWeights} for equal weights.

\section{Estimates for the discrete energies}\label{MainResults_energies}

Let $K^{\psi}_{d}$ be the positive definite function
\begin{equation}\label{kernelpsi}
 K^{\psi}_{d}(t)=\sum\limits_{\ell=0}^{\infty}\psi(\ell)Z(d,\ell)
 P_{\ell}^{(d)}( t), \qquad \psi(\ell)\geq 0.
\end{equation}
For a set $X_{N}$ of $N$ points on the sphere $\mathbb{S}^{d}$ we consider the discrete energy
\begin{equation}\label{Energy}
E(K_{d}^{\psi}, X_{N}):=
\frac{1}{N^{2}}\sum\limits_{k,j=1}^{N}
K^{\psi}_{d}
(\langle\mathbf{x}_{k},\mathbf{x}_{j}\rangle)
\end{equation}
and denote by $\mathcal{E}(K_{d}^{\psi},N)$ the minimal discrete energy of $N$ points on the sphere,
\begin{equation}\label{minEnergy}
\mathcal{E}(K_{d}^{\psi},N):=\inf\limits_{X_{N}}E(K_{d}^{\psi}, X_{N}),
\end{equation}
where the infimum is taken over all $N$-point subsets of $\mathbb{S}^{d}$.

\begin{theorem}\label{theoremEnergy}
Let $d\geq2$ be fixed and $\psi\in \mathfrak{M}_{C} \cap \Theta_{d}$. Then
\begin{equation}\label{theoremEnergyEstimate}
\psi(0)+
C_{d,\psi}^{(1)}\, \psi\big(N^{\frac{1}{d}} \big)\leq \mathcal{E}(K_{d}^{\psi},N)\leq \psi(0)+
C_{d,\psi}^{(2)}\, \psi\big(N^{\frac{1}{d}} \big), \qquad N\rightarrow\infty.
\end{equation}
The constants $C_{d,\psi}^{(1)}$ and $C_{d,\psi}^{(2)}$ depend only on $d$ and
$\psi$; they are independent of the number $N$ of points.
\end{theorem}

Theorem~\ref{theoremEnergy} follows from the following two lemmas.

\begin{lemma}\label{Lemma1}
Let $d\geq2$ be fixed, $\psi\in \mathfrak{M}_{C} \cap \Theta_{d}$, and let
$\{X_{N}\}$ be a sequence of $N$-point well-separated spherical $t$-designs with
$N\asymp t^{d}$. Then there exists a positive constant $C_{d,\psi}$ such that
\begin{equation}\label{lemma1}
E(K_{d}^{\psi}, X_{N})-\psi(0)
\leq C_{d,\psi}\,
 \psi\big(N^{\frac{1}{d}} \big).
\end{equation}
\end{lemma}

\begin{lemma}\label{Lemma2}
Let $d\geq2$ be fixed, $\psi\in \mathfrak{M}_{C} \cap \Theta_{d}$, and let $X_{N}$
be an arbitrary $N$-point set. Then there exists a positive
constant $C_{d,\psi}$ such that
\begin{equation}\label{lemmaLowerBound}
E(K_{d}^{\psi}, X_{N}) -\psi(0)
  \geq C_{d,\psi}\,\psi\big(N^{\frac{1}{d}} \big).
\end{equation}
\end{lemma}

Indeed, by \eqref{wceKernelHs} with equal weights,
$E(K_{d}^{\psi},X_{N})-\psi(0)=\mathrm{wce}(Q[X_{N}];\mathbb{H}^{\psi}_{d}(\mathbb{S}^{d}))^{2}$.
Hence Lemma~\ref{Lemma1} follows from Theorem~\ref{theoremWorstCaseUpperLabel}
(well-separated designs with equal weights have property (R), and $t\asymp N^{1/d}$),
and Lemma~\ref{Lemma2} follows from Theorem~\ref{theoremLowerBoundLabel}.

Examples of functions satisfying the condition $\psi\in\mathfrak{M}_{C}\cap \Theta_{d}$
are the functions
\begin{align}
\psi_{1}(t)&=(t+1)^{-s}, && s>d; \label{example1}\\
\psi_{2}(t)&=\frac{1}{(t+1)^{s}\ln^{\alpha}(t+c)}, && s>d,\ \alpha\geq 0,\ c>1; \label{example2}\\
\psi_{3}(t)&=\frac{\ln^{\alpha}(t+c)}{(t+1)^{s}}, && s>d,\ \alpha\geq0,\ c>e^{\frac{2\alpha}{s-d}}-1. \label{example3}
\end{align}

\begin{corollary}\label{particularCase}
Let $d\geq2$ be fixed. Then, as $N\to\infty$,
\begin{align*}
\mathcal{E}(K_{d}^{\psi_{1}},N)-\psi_{1}(0) &\asymp N^{-\frac{s}{d}},\\
\mathcal{E}(K_{d}^{\psi_{2}},N)-\psi_{2}(0) &\asymp N^{-\frac{s}{d}}(\ln N)^{-\alpha},\\
\mathcal{E}(K_{d}^{\psi_{3}},N)-\psi_{3}(0) &\asymp N^{-\frac{s}{d}}(\ln N)^{\alpha},
\end{align*}
where the constants in $\asymp$ depend only on $d$, $s$, $\alpha$ and $c$.
\end{corollary}

\section{Upper estimates for the worst-case error in \texorpdfstring{$\mathbb{H}^{\psi}_{d}(\mathbb{S}^{d})$}{generalized Sobolev spaces} for jittered sampling}\label{upper_results_jittered}

We consider area-regular partitions $\{A_{1},\ldots,A_{N}\}$ of $\mathbb{S}^{d}$
(i.e., $\sigma_{d}(A_{i})=\frac{1}{N}$) for which all regions $A_{i}$ have small
diameters: $\mathrm{diam}(A_{i})\leq C N^{-\frac{1}{d}}$, $i=1,\ldots,N$, where
$C$ is a constant independent of $N$ (see, e.g., \cite{GiganteLeopardi2017:Diameter}).

Let $\sigma_{i}^{*}$ be the restriction of the measure $N\sigma_{d}$ to $A_{i}$,
i.e., $\sigma_{i}^{*}(\cdot)=N\sigma_{d}(A_{i}\cap \cdot)$. Then each
$\sigma_{i}^{*}$ is a probability measure.

We will use the following result.

\begin{proposition}[{\cite{GrabnerStepanyukJAT}}]\label{theorem_det}
Let $K_{d}(t):=\sum_{n=0}^{\infty}a_{n}P_{n}^{(d)}(t)$, $a_{n}\geq 0$,
be a continuous function on $[-1,1]$.
Then there exists a positive constant $C_{d}$ such that for the energy
$E(K_{d}, X_{N})=\frac{1}{N^{2}}\sum_{i,j=1}^{N}K_{d}(\langle\mathbf{x}_{i},\mathbf{x}_{j}\rangle)$
of the form \eqref{Energy} the following estimate holds:
\begin{multline}\label{theoremDet}
\int\limits_{A_{1}}\cdots\int\limits_{A_{N}}E( K_{d}, X_{N})\,d\sigma_{1}^{*}(\mathbf{x}_{1})\cdots d\sigma_{N}^{*}(\mathbf{x}_{N})-a_{0} \\
\leq \frac{C_{d}}{N}\left(N^{-\frac{2}{d}}\sum\limits_{n=1}^{[N^{1/d}]} a_{n}n^{2}+\sum\limits_{n=[N^{1/d}]+1}^{\infty} a_{n} \right).
\end{multline}
\end{proposition}

Applying \eqref{theoremDet} to the reproducing kernel of
$\mathbb{H}^{\psi}_{d}(\mathbb{S}^{d})$ (so that $a_{n}=\psi(n)Z(d,n)\asymp\psi(n)n^{d-1}$),
we obtain
\begin{multline}\label{theoremDet_psi}
\int\limits_{A_{1}}\cdots\int\limits_{A_{N}}E( K^{\psi}_{d}, X_{N})\,d\sigma_{1}^{*}(\mathbf{x}_{1})\cdots d\sigma_{N}^{*}(\mathbf{x}_{N})-\psi(0) \\
\leq \frac{C_{d}}{N}\left(N^{-\frac{2}{d}}\sum\limits_{n=1}^{[N^{1/d}]} \psi(n) n^{d+1}+\sum\limits_{n=[N^{1/d}]+1}^{\infty} \psi(n)n^{d-1} \right).
\end{multline}

Since $\psi\in \Theta_{d}$, the sequence $\psi(n) n^{\alpha}$, $\alpha=d+\varepsilon$,
$\varepsilon>0$, almost decreases; hence
\begin{equation}\label{sum_2}
\sum\limits_{n=[N^{1/d}]+1}^{\infty} \psi(n)n^{d-1}
 \ll
\psi\big(N^{\frac{1}{d}}\big)\big( N^{\frac{1}{d}}\big)^{d+\varepsilon} \sum\limits_{n=[N^{1/d}]+1}^{\infty}n^{-1-\varepsilon}
\ll N \psi\big(N^{\frac{1}{d}}\big)
\end{equation}
and
\begin{equation}\label{theoremDet_psi_v2}
N^{-\frac{2}{d}}\sum\limits_{n=1}^{[N^{1/d}]} \psi(n) n^{d+1}
\ll N^{-\frac{2}{d}}\sum\limits_{n=1}^{[N^{1/d}]}  n^{1-\varepsilon}
\ll
\begin{cases}
N^{-\frac{\varepsilon}{d}}, & 0<\varepsilon<2,\\[1mm]
N^{-\frac{2}{d}}\ln N, & \varepsilon=2,\\[1mm]
N^{-\frac{2}{d}}, & \varepsilon>2,
\end{cases}
\qquad N\geq2.
\end{equation}
Moreover, since $\psi\in\Theta_{d}$, we have
$\psi(N^{1/d})\ll N^{-\frac{d+\varepsilon}{d}}=N^{-1-\frac{\varepsilon}{d}}$.
Combining this with \eqref{theoremDet_psi}, \eqref{sum_2} and \eqref{theoremDet_psi_v2}, we obtain
\begin{align}\label{theoremDet_psi_v1}
&\int\limits_{A_{1}}\cdots\int\limits_{A_{N}}E( K^{\psi}_{d}, X_{N})\,d\sigma_{1}^{*}(\mathbf{x}_{1})\cdots d\sigma_{N}^{*}(\mathbf{x}_{N})-\psi(0) \notag\\
&\qquad\ll N^{-1-\frac{2}{d}}\sum\limits_{n=1}^{[N^{1/d}]} \psi(n) n^{d+1}+\psi\big(N^{\frac{1}{d}}\big)
\ll
\begin{cases}
N^{-1-\frac{\varepsilon}{d}}, & 0<\varepsilon<2,\\[1mm]
N^{-1-\frac{2}{d}}\ln N, & \varepsilon=2,\\[1mm]
N^{-1-\frac{2}{d}}, & \varepsilon>2,
\end{cases}
\qquad N\geq2.
\end{align}

\section{QMC designs for \texorpdfstring{$\mathbb{H}^{\psi}_{d}(\mathbb{S}^{d})$}{generalized Sobolev spaces} and low-discrepancy sequences}\label{QMC}

\subsection{QMC designs for \texorpdfstring{$\mathbb{H}^{s}(\mathbb{S}^{d})$}{Sobolev spaces} and \texorpdfstring{$\mathbb{H}^{\psi}_{d}(\mathbb{S}^{d})$}{generalized Sobolev spaces}}

We first recall the definition of QMC designs for the Sobolev spaces
$\mathbb{H}^{s}(\mathbb{S}^{d})$.

\begin{definition}[{\cite{Brauchart-Saff-Sloan+2014:qmc_designs}}]
Given $s>\frac{d}{2}$, a sequence $\{X_{N}\}_{N}$ of $N$-point
configurations on $\mathbb{S}^{d}$ with $N\rightarrow\infty$ is said to be a
sequence of QMC designs for $\mathbb{H}^{s}(\mathbb{S}^{d})$ if there exists
$c(s,d)>0$, independent of $N$, such that
\begin{equation}\label{QmcHsDefinition}
\sup\limits_{f\in \mathbb{H}^{s},\ \|f\|_{\mathbb{H}^{s}}\leq1 }
 \left|\frac{1}{N}\sum\limits_{\mathbf{x}\in X_{N}}f(\mathbf{x})-\int_{\mathbb{S}^{d}}f(\mathbf{x})\,d\sigma_{d}(\mathbf{x}) \right|\leq\frac{c(s,d)}{N^{\frac{s}{d}}}.
\end{equation}
\end{definition}

For the spaces $\mathbb{H}^{(\frac{d}{2},\gamma)}(\mathbb{S}^{d})$, $\gamma>\frac{1}{2}$,
of critical smoothness $s=\frac{d}{2}$ with logarithmic weights, sequences of QMC
designs were studied in \cite{GrabnerStepanyukComplexity}.

We define sequences of QMC designs for the Hilbert spaces
$\mathbb{H}^{\psi}_{d}(\mathbb{S}^{d})$ in the same way as for the Sobolev spaces
$\mathbb{H}^{s}(\mathbb{S}^{d})$, $s>\frac{d}{2}$, taking into account the optimal
order given by Theorems~\ref{theoremWorstCaseUpperLabel} and~\ref{theoremLowerBoundLabel}.

\begin{definition}
Given $\psi\in \mathfrak{M}_{C} \cap \Theta_{d}$, a sequence $\{X_{N}\}_{N}$ of $N$-point
configurations on $\mathbb{S}^{d}$ with $N\rightarrow\infty$ is said to be a
sequence of QMC designs for $\mathbb{H}^{\psi}_{d}(\mathbb{S}^{d})$ if there exists
$c(\psi, d)>0$, independent of $N$, such that
\begin{equation}\label{QMCdefinition}
\sup\limits_{f\in \mathbb{H}^{\psi}_{d},\ \|f\|_{\mathbb{H}^{\psi}_{d}} \leq1 }
 \left|\frac{1}{N}\sum\limits_{\mathbf{x}\in X_{N}}f(\mathbf{x})-\int_{\mathbb{S}^{d}}f(\mathbf{x})\,d\sigma_{d}(\mathbf{x}) \right|\leq c(\psi,d)\,\psi^{\frac{1}{2}}\big(N^{\frac{1}{d}} \big).
\end{equation}
\end{definition}

We will use the following representation of the worst-case error.

\begin{proposition}[{\cite[Proposition~11]{Brauchart-Saff-Sloan+2014:qmc_designs}}]\label{proposition_fromBrauchart-Saff-Sloan+2014}
For $s>\frac{d}{2}$ let $\mathbb{H}^{s}(\mathbb{S}^{d})$ be the Hilbert space with norm
\begin{equation}\label{normSobolev_s}
\|f\|_{ \mathbb{H}^{s}}=\bigg(\sum\limits_{\ell=0}^{\infty}\sum\limits_{k=1}^{Z(d,\ell)}
\frac{1}{a_{\ell}^{(s)}}\,|\hat{f}_{\ell,k}|^{2}\bigg)^{\frac{1}{2}},
\end{equation}
where $(a_{\ell}^{(s)})_{\ell}$ is a sequence of positive real numbers such that
$a_{\ell}^{(s)} \asymp (1+\ell)^{-2s}$, and let
\begin{equation*}
\mathcal{K}^{(s)}(\langle\mathbf{x},\mathbf{y}\rangle)=
\sum\limits_{\ell=1}^{\infty}a_{\ell}^{(s)} Z(d,\ell) P_{\ell}^{(d)}(\langle\mathbf{x},\mathbf{y}\rangle).
\end{equation*}
Then for a rule $Q[X_{N}]$ with node set $X_{N}=\{\mathbf{x}_{1}, \ldots, \mathbf{x}_{N}\}\subset \mathbb{S}^{d}$
\begin{align}\label{equality_proposition_fromBrauchart-Saff-Sloan+2014}
  \mathrm{wce}(Q[X_{N}]; \mathbb{H}^{s})
  &=\left(\frac{1}{N^{2}} \sum\limits_{i=1}^{N}\sum\limits_{j=1}^{N} \mathcal{K}^{(s)} (\langle\mathbf{x}_{j},\mathbf{x}_{i}\rangle) \right)^{\frac{1}{2}}
  \notag\\
  &=\left(\sum\limits_{\ell=1}^{\infty}\sum\limits_{k=1}^{Z(d,\ell)} a_{\ell}^{(s)}
  \left|\frac{1}{N} \sum\limits_{j=1}^{N}Y_{\ell,k}^{(d)}(\mathbf{x}_{j}) \right|^{2}\right)^{\frac{1}{2}}.
\end{align}
\end{proposition}

In the same way one shows that for the worst-case error in the Hilbert spaces
$\mathbb{H}^{\psi}_{d}(\mathbb{S}^{d})$
\begin{align}\label{psi_equality_prop_fromBrauchart-Saff-Sloan+2014}
\mathrm{wce}(Q[X_{N}]; \mathbb{H}^{\psi}_{d})
&=
\left(\frac{1}{N^{2}} \sum\limits_{i=1}^{N}\sum\limits_{j=1}^{N} \tilde{K}^{\psi}_{d} (\langle\mathbf{x}_{j},\mathbf{x}_{i}\rangle) \right)^{\frac{1}{2}}
 \notag \\
&=
  \left(\sum\limits_{\ell=1}^{\infty}\sum\limits_{k=1}^{Z(d,\ell)} \psi(\ell)
  \left|\frac{1}{N} \sum\limits_{j=1}^{N}Y_{\ell,k}^{(d)}(\mathbf{x}_{j}) \right|^{2}\right)^{\frac{1}{2}},
\end{align}
where
\begin{equation}\label{kernelpsi_tilde}
 \tilde{K}^{\psi}_{d}(t)=\sum\limits_{\ell=1}^{\infty}\psi(\ell)Z(d,\ell)
 P_{\ell}^{(d)}( t), \qquad \psi(\ell)\geq 0.
\end{equation}
It follows immediately that
\begin{equation}\label{wce_comparison}
\mathrm{wce}(Q[X_{N}]; \mathbb{H}^{\psi_{1}}_{d})\leq
\mathrm{wce}(Q[X_{N}]; \mathbb{H}^{\psi_{2}}_{d})
\end{equation}
whenever $\psi_{1}(k)\leq \psi_{2}(k)$ for all $k\in\mathbb{N}$.

\begin{theorem}\label{theoremMinimizersQMC}
Let $\psi\in \mathfrak{M}_{C} \cap \Theta_{d}$. If $X_{N}^{*}$, $N = 2,3,4,\ldots$,
minimizes the energy functional
\begin{equation*}
\sum_{j=1}^{N} \sum_{i=1}^{N} \tilde{K}^{\psi}_{d} (\langle\mathbf{x}_{j},\mathbf{x}_{i}\rangle),
\end{equation*}
then there exists $c(\psi,d) > 0$, depending on the
$\mathbb{H}^{\psi}_{d}(\mathbb{S}^{d})$-norm, such that for all $N \geq 2$
\begin{equation*}
\mathrm{wce}\big(Q[X_{N}^{*}]; \mathbb{H}^{\psi}_{d}(\mathbb{S}^{d})\big)
\leq c(\psi,d)\, \psi^{\frac{1}{2}}\big(N^{\frac{1}{d}} \big).
\end{equation*}
Consequently, $(X_{N}^{*})$ is a sequence of QMC designs for $\mathbb{H}^{\psi}_{d}(\mathbb{S}^{d})$.
\end{theorem}

\begin{proof}[Proof of Theorem~\ref{theoremMinimizersQMC}]
By \eqref{psi_equality_prop_fromBrauchart-Saff-Sloan+2014}, the minimizer $X_{N}^{*}$
has a worst-case error not exceeding that of any other $N$-point set, in
particular that of a well-separated spherical $t$-design with $N\asymp t^{d}$.
The claim therefore follows from Lemma~\ref{Lemma1}.
\end{proof}

The next result says, in essence, that the worst-case errors in
$\mathbb{H}^{\psi_{2}}_{d}(\mathbb{S}^{d})$ of a given sequence of QMC designs for
$\mathbb{H}^{\psi_{1}}_{d}(\mathbb{S}^{d})$, where $\psi_{1} \leq \psi_{2}$, always
decay at least at the rate $\mathcal{O}\big(\psi_{2}^{1/2}(N^{1/d})\big)$ and
at most at the rate $\mathcal{O}\big(\psi_{1}^{1/2}(N^{1/d})\big)$.

\begin{theorem}\label{theoremQMCpsi12}
Let $\psi_{1},\psi_{2}\in\mathfrak{M}_{C} \cap \Theta_{d}$ with $\psi_{1}\leq \psi_{2}$.
If $(X_{N})$ is a sequence of QMC designs for $\mathbb{H}^{\psi_{1}}_{d}(\mathbb{S}^{d})$, then
\begin{equation}\label{QMC_psi1_psi2}
\mathrm{wce}\big(Q[X_{N}]; \mathbb{H}^{\psi_{2}}_{d}(\mathbb{S}^{d})\big)
\leq c(\psi_{1}, \psi_{2},d)\,\psi_{2}^{\frac{1}{2}}\big(N^{\frac{1}{d}} \big),
\end{equation}
where $c(\psi_{1}, \psi_{2}, d) > 0$ depends on the norms of
$\mathbb{H}^{\psi_{1}}_{d}(\mathbb{S}^{d})$ and $\mathbb{H}^{\psi_{2}}_{d}(\mathbb{S}^{d})$,
but is independent of $N$.
\end{theorem}

\subsection{Low-discrepancy sequences}\label{section:low_discrepancy_seq}

The Sobolev space $\mathbb{H}^{(d+1)/2}(\mathbb{S}^{d})$, equipped with the distance
kernel $K_{\mathrm{dist}}$ as reproducing kernel (see \cite{Brauchart-Saff-Sloan+2014:qmc_designs}),
is special in the sense that the worst-case error
$\mathrm{wce}(Q[X_{N}]; \mathbb{H}^{(d+1)/2}(\mathbb{S}^{d}))$ of a QMC rule with
node set $X_{N} = \{\mathbf{x}_{1},\ldots,\mathbf{x}_{N}\}$ can be interpreted as the
spherical cap $L_{2}$-discrepancy of $X_{N}$, defined by
\begin{equation}\label{eq:36}
D^{C}_{L_{2}}(X_{N})
:=
\left\{
\int_{0}^{\pi}
\int_{\mathbb{S}^{d}}
\left|
\frac{|X_{N} \cap S(\mathbf{x};\theta)|}{N}
-
\sigma_{d}(S(\mathbf{x};\theta))
\right|^{2}
 d\sigma_{d}(\mathbf{x})\, \sin\theta \, d\theta
\right\}^{1/2},
\end{equation}
where $|X_{N} \cap S(\mathbf{x};\theta)|$ denotes the number of points of $X_{N}$
in the spherical cap $S(\mathbf{x};\theta)$.
Indeed, Stolarsky's invariance principle~\cite{Stolarsky1973} asserts that
\begin{equation}\label{eq:37}
\left(
V_{-1}(\mathbb{S}^{d})
-
\frac{1}{N^{2}}
\sum_{j=1}^{N}
\sum_{i=1}^{N}
|\mathbf{x}_{j} - \mathbf{x}_{i}|
\right)^{1/2}
=
\frac{1}{\sqrt{\gamma_{d}}}
\, D^{C}_{L_{2}}(X_{N}),
\end{equation}
where
$V_{-1}(\mathbb{S}^{d}):=\int_{\mathbb{S}^{d}}\int_{\mathbb{S}^{d}}|\mathbf{x}-\mathbf{y}|\,d\sigma_{d}(\mathbf{x})\,d\sigma_{d}(\mathbf{y})$
is the average distance on $\mathbb{S}^{d}$ and $\gamma_{d}>0$ is a constant
depending only on $d$ (see \cite{Brauchart-Saff-Sloan+2014:qmc_designs}).
The left-hand side of \eqref{eq:37} is precisely the worst-case error in
$\mathbb{H}^{(d+1)/2}(\mathbb{S}^{d})$ with the kernel $K_{\mathrm{dist}}$.
As a consequence, one obtains the following result.

\begin{corollary}[{\cite[Corollary~17]{Brauchart-Saff-Sloan+2014:qmc_designs}}]
Minimizers of the spherical cap $L_{2}$-discrepancy form a sequence of QMC designs
for $\mathbb{H}^{(d+1)/2}(\mathbb{S}^{d})$.
\end{corollary}

A related concept is the spherical cap $L_{\infty}$-discrepancy of an
$N$-point set $X_{N}$ on $\mathbb{S}^{d}$, defined by
\begin{equation}\label{eq:38}
D^{C}_{L_{\infty}}(X_{N})
:=
\sup_{S}
\left|
\frac{|X_{N} \cap S|}{N}
-
\sigma_{d}(S)
\right|,
\end{equation}
where the supremum is taken over all spherical caps $S\subset\mathbb{S}^{d}$.
Note that
\begin{equation*}
D^{C}_{L_{2}}(X_{N}) \leq \sqrt{2}\, D^{C}_{L_{\infty}}(X_{N}).
\end{equation*}

\begin{proposition}\label{prop_discrepancy}
Let $\psi\in \mathfrak{M}_{C} \cap \Theta_{d+1}$. Then every $N$-point
configuration $X_{N}$ on $\mathbb{S}^{d}$ satisfies
\begin{equation}\label{eq:39}
\mathrm{wce}(Q[X_{N}]; \mathbb{H}^{\psi}_{d}(\mathbb{S}^{d}))
\leq c_{\psi,d}\, D^{C}_{L_{\infty}}(X_{N}),
\end{equation}
where $c_{\psi,d} > 0$ depends on the $\mathbb{H}^{\psi}_{d}(\mathbb{S}^{d})$-norm but is
independent of $N$.
\end{proposition}

\begin{proof}[Proof of Proposition~\ref{prop_discrepancy}]
For $\psi\in\Theta_{d+1}$ we have $\psi(\ell)\ll(1+\ell)^{-(d+1)}$, so by
\eqref{psi_equality_prop_fromBrauchart-Saff-Sloan+2014} and
\eqref{equality_proposition_fromBrauchart-Saff-Sloan+2014} the worst-case error in
$\mathbb{H}^{\psi}_{d}(\mathbb{S}^{d})$ is bounded by a constant multiple of the
worst-case error in $\mathbb{H}^{(d+1)/2}(\mathbb{S}^{d})$. The claim now follows from
\eqref{eq:37} and the inequality $D^{C}_{L_{2}}(X_{N}) \leq \sqrt{2}\, D^{C}_{L_{\infty}}(X_{N})$.
\end{proof}

Proposition~\ref{prop_discrepancy} shows that point sets with small spherical cap
discrepancy have small worst-case errors in $\mathbb{H}^{\psi}_{d}(\mathbb{S}^{d})$,
and are therefore well suited for numerical integration in these spaces.
Recall that a sequence $(X_{N})$ of $N$-point configurations on $\mathbb{S}^{d}$ is
asymptotically uniformly distributed if and only if
$D^{C}_{L_{\infty}}(X_{N}) \to 0$ as $N \to \infty$ (see, e.g., \cite{DrmotaTichy}).
Hence, by \eqref{eq:39}, the worst-case error in $\mathbb{H}^{\psi}_{d}(\mathbb{S}^{d})$
of the equal-weight rule $Q[X_{N}]$ tends to zero for every asymptotically uniformly
distributed sequence, and the faster $D^{C}_{L_{\infty}}(X_{N})$ decays, the faster
the worst-case error decays. In particular, low-discrepancy sequences on
$\mathbb{S}^{d}$ yield efficient quasi-Monte Carlo rules for
$\mathbb{H}^{\psi}_{d}(\mathbb{S}^{d})$.


\end{document}